\pdfoutput=1
\documentclass[a4paper,fleqn]{cas-dc}

\usepackage[numbers]{natbib}
\usepackage{amsmath}
\usepackage{amssymb}
\usepackage{graphicx}
\usepackage{url}

\newtheorem{theo}{Theorem}
\newtheorem{lema}{Lemma}
\newdefinition{assum}{Assumption}
\newdefinition{definition}{Definition}
\newdefinition{rmk}{Remark}

\ExplSyntaxOn
\RenewDocumentCommand \printorcid { }
{
  \group_begin:
    \tex_let:D \thefootnote \relax \footnotetext
    {
      \raggedright
      \textsc{orcid}s:\c_space_token
      \seq_use:Nn \g_stm_orcid_seq { ;~ }
    }
  \group_end:
}
\ExplSyntaxOff

\begin{document}
\setlength{\mathindent}{0pt}
\let\WriteBookmarks\relax
\def\floatpagepagefraction{1}
\def\textpagefraction{.001}

\shorttitle{Robust Event-Triggered Extremum Seeking: A Small Gain Paradigm}
\shortauthors{V.H.P. Rodrigues et al.}

\title [mode = title]{Robust Event-Triggered Extremum Seeking: A Small Gain Paradigm}
\tnotemark[1]
\tnotetext[1]{This work was financed in part by the Coordena{\c c}{\~a}o de Aperfei{\c c}oamento de Pessoal de N{\'i}vel Superior -- Brasil (CAPES) -- Finance Code 001. The authors also acknowledge the Brazilian Funding Agencies Conselho Nacional de Desenvolvimento Cient{\'i}fico e Tecnol{\'o}gico (CNPq) and Funda{\c c}{\~a}o de Amparo {\`a} Pesquisa do Estado do Rio de Janeiro (FAPERJ).}

\author[1]{Victor Hugo Pereira Rodrigues}[orcid=0000-0002-1600-7704]
\cormark[1]
\ead{victor.rodrigues@uerj.br}

\author[1]{Tiago Roux Oliveira}[orcid=0000-0002-2232-8715]
\ead{tiagoroux@uerj.br}

\affiliation[1]{organization={Department of Electronics and Telecommunication Engineering, State University of Rio de Janeiro (UERJ)},
            city={Rio de Janeiro},
            state={RJ},
            country={Brazil}}

\author[2]{Miroslav Krsti{\'c}}[orcid=0000-0002-5523-941X]
\ead{mkrstic@ucsd.edu}

\affiliation[2]{organization={Department of Mechanical and Aerospace Engineering, University of California San Diego (UCSD)},
            city={La Jolla},
            state={CA},
            country={USA}}

\author[3]{Zhong-Ping Jiang}[orcid=0000-0002-4868-9359]
\ead{zjiang@nyu.edu}

\affiliation[3]{organization={Department of Electrical and Computer Engineering, Tandon School of Engineering, New York University (NYU)},
            city={Brooklyn},
            state={NY},
            country={USA}}

\cortext[1]{Corresponding author}

\begin{abstract}
This paper proposes a robust event-triggered implementation of the classical gradient-based extremum seeking control for multivariable quadratic static maps. The triggering rule is formulated directly on the measured gradient estimate, and not on its average, and includes a positive offset, in the spirit of the small-gain paradigm for robust event-triggered control. The stability analysis is carried out directly on the dynamics of the parameter estimation error, without resorting to averaging theorems. By exploiting the exact rank-one structure of the demodulated gradient, a quadratic Lyapunov function is combined with a persistence of excitation argument to prove that, for sufficiently high dither frequencies, the estimation error converges exponentially to a small neighborhood of the origin, whose size depends on the dither amplitude, the dither frequency, the relative threshold and the offset of the triggering rule. Moreover, a uniform positive lower bound for the inter-execution times is explicitly derived, which rules out the Zeno behavior.
\end{abstract}

\begin{highlights}
\item Event-triggered extremum seeking designed on the measured gradient, not its average.
\item Static triggering rule with offset, robust to non-vanishing dither perturbations.
\item ISS gain of the extremum seeking loop obtained without averaging theorems.
\item Small-gain condition between the ESC dynamics and the event trigger.
\item Explicit uniform lower bound for the inter-execution times (no Zeno behavior).
\end{highlights}

\begin{keywords}
Extremum seeking \sep Event-triggered control \sep Small-gain theorem \sep Input-to-state stability \sep Persistence of excitation \sep Real-time optimization
\end{keywords}

\maketitle

\section{Introduction}

Extremum seeking control (ESC) is a model-free, real-time optimization method that steers the input of an unknown map to its extremum by using only output measurements and periodic probing signals \cite{AK:2003,KW:2000,K:2014}. Since its stability was formally established in \cite{KW:2000}, ESC has been extended to multivariable maps and Newton-based schemes \cite{GKN:2012}, to maps subject to delays and PDE actuation dynamics \cite{OKT:2017,OK:2021,FOK:2023,TRO_book2022}, and has been applied to a variety of engineering problems, such as source seeking with nonholonomic vehicles \cite{ZAGSK:2007}, photovoltaic microconverters \cite{GKS:2014}, RF impedance matching \cite{GUO:2025}, neuromuscular electrical stimulation \cite{TRO:2020}, feedback gain tuning \cite{M:2016} and attitude optimization \cite{SK:2024}.

In networked and embedded implementations, updating the control signal continuously, or periodically at a high rate, wastes communication and computational resources. Event-triggered control addresses this issue by updating the control action only when a state-dependent triggering condition is violated \cite{T:2007,HJT:2012}, and it has been developed for nonlinear \cite{ZLJ:2017}, linear time-varying \cite{MMBJ:2022} and infinite-dimensional \cite{KEK:2024} systems. Event-triggered ESC was introduced in \cite{ROHDK:2025}, and later extended to Newton-based ESC \cite{ROKT:2025,ROKT:2026}, to discrete-time multivariable maps \cite{ROKA:2026} and to Nash equilibrium seeking in noncooperative games \cite{ROKB:2024a,ROKB:2026}. In these works, the triggering condition is designed for the \emph{average} closed-loop system and the stability of the original system is then recovered by averaging theory.

In this paper, we follow a different route, inspired by the small-gain paradigm for robust event-triggered control of nonlinear systems \cite{LJ:2015,LZJ:2020}, which builds on the ISS framework \cite{PJ:2006} and on the small-gain theory of interconnected systems \cite{LHJ:2012}; see also \cite{KK:2027} for a recent alternative to small-gain design. The event-triggered ESC closed loop is viewed as the interconnection of the parameter estimation error dynamics and the event trigger, in which the sampling error and the oscillatory terms generated by the dither signals act as perturbations. The main contributions are:
\begin{itemize}
\item a static event-triggered mechanism with a positive offset, implemented directly on the measured gradient estimate (not on its average), which is robust with respect to the non-vanishing oscillatory perturbations inherent to ESC;
\item an ISS characterization of the extremum seeking dynamics with respect to the sampling error, obtained directly on the estimation error dynamics without averaging theorems, which exploits the structure of the demodulated gradient together with a persistence of excitation argument;
\item a small-gain condition between the ISS gain of the extremum seeking dynamics and the gain of the event trigger, which guarantees local exponential practical stability and gives an explicit estimate of the residual set;
\item an explicit and uniform lower bound for the inter-execution times, which excludes the Zeno behavior.
\end{itemize}

\textit{Notation:} $\|\cdot\|$ denotes the Euclidean norm of vectors and the corresponding induced norm of matrices. $\lambda_{\min}(\cdot)$ and $\lambda_{\max}(\cdot)$ denote the minimum and maximum eigenvalues of a real symmetric matrix. $\mathbb{N}=\{0,1,2,\ldots\}$.

\section{Problem Formulation}

Consider the following nonlinear static map
\begin{align}
y(t)&=Q(\theta(t)) \label{eq:y_v1} \\
&= Q^{\ast}+\frac{1}{2}(\theta(t)-\theta^{\ast})^{\top}H^{\ast}(\theta(t)-\theta^{\ast}) \label{eq:y_v2} \\
&=Q^{\ast}+\frac{1}{2}\sum_{j=1}^{n}\sum_{k=1}^{n}H_{jk}^{\ast}(\theta_{j}(t)-\theta^{\ast}_{j})(\theta_{k}(t)-\theta^{\ast}_{k})\,, \label{eq:y_v3}
\end{align}
where $Q^{\ast}\in\mathbb{R}$ is the extremum value, $H^{\ast}=H^{\ast\top}\in\mathbb{R}^{n\times n}$ is the Hessian matrix, $\theta^{\ast}\in\mathbb{R}^{n}$ is the optimizer and $\theta(t)\in\mathbb{R}^{n}$ is the adjustable input. The output $y(t)\in\mathbb{R}$ is measured and $\theta(t)$ can be adjusted in real time, characterizing an extremum seeking problem.

\begin{assum}\label{assumption1}
The parameters $\theta^{\ast}$, $Q^{\ast}$ and $H^{\ast}=H^{\ast\top}$ of the map (\ref{eq:y_v1})--(\ref{eq:y_v3}) are unknown. The Hessian matrix $H^{\ast}$ is definite and its sign is known.
\end{assum}

Quadratic maps are commonly employed in the ESC literature, since they allow the structure of the gradient estimate to be explicitly characterized, while isolating the effects of the proposed control mechanism. Moreover, any smooth map can be locally approximated by its second-order Taylor expansion around a nondegenerate extremum, so that the quadratic map (\ref{eq:y_v2}) is representative of the local behavior of general ESC problems. If $H^{\ast}>0$, the objective is to minimize $Q(\theta)$; if $H^{\ast}<0$, the objective is to maximize $Q(\theta)$. In both cases, the goal is to steer $\theta(t)$ to a small neighborhood of the unknown optimizer $\theta^{\ast}$. Throughout the paper, we define
\begin{align}
\bar{H}:=\text{sgn}(H^{\ast})H^{\ast}>0\,, \nonumber \\
h_{m}:=\lambda_{\min}(\bar{H})\,, \quad h_{M}:=\lambda_{\max}(\bar{H})\,, \label{eq:Hbar}
\end{align}
where $\text{sgn}(H^{\ast})=1$ if $H^{\ast}>0$ and $\text{sgn}(H^{\ast})=-1$ if $H^{\ast}<0$. Notice that $h_{M}=\|H^{\ast}\|$.

\section{Event-Triggered Extremum Seeking}

\subsection{Dither Signals and Gradient Estimate}

\begin{figure*}[pos=!tb,align=\centering]
\centering
\includegraphics[width=0.9\textwidth]{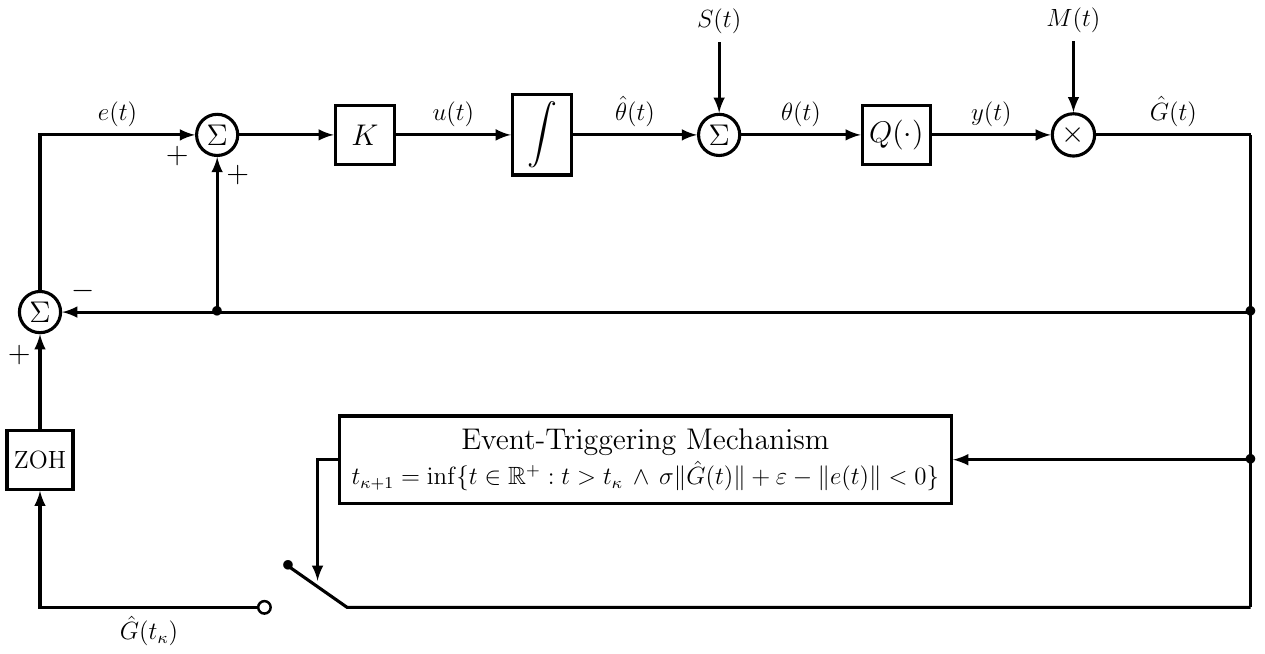}
\caption{Block diagram of the robust event-triggered extremum seeking scheme.}
\label{fig:BD_ETESC}
\end{figure*}

The proposed event-triggered extremum seeking scheme is illustrated in Fig.~\ref{fig:BD_ETESC}. The perturbation and demodulation (dither) signals are \cite{GKN:2012,K:2014}
\begin{align}
S(t)&= \left[a_{1}\sin\left(\omega_1 t\right),\ldots,a_{n}\sin\left(\omega_n t\right)\right]^{\top}\,, \label{eq:S_v1} \\
M(t)&=\left[a_{1}\sin\left(\omega_1 t\right),\ldots,a_{n}\sin\left(\omega_n t\right)\right]^{\top}\,, \label{eq:M_v1}
\end{align}
where $a_{i}>0$ are the dither amplitudes and
\begin{align}
\omega_{i}=\omega_{i}'\omega \,, \quad i \in \left\{1,\ldots\,,n\right\}\,, \label{eq:omegai_event}
\end{align}
with $\omega>0$ a common frequency scale and $\omega_{i}'=p_{i}/q$ positive rational numbers, where $p_{i}$ and $q$ are positive integers. We also define
\begin{align}
A:=\text{diag}\left\{a_{1}\,,\ldots\,,a_{n}\right\}\,, \quad a:=\sqrt{\sum_{i=1}^{n}a_{i}^{2}}\,, \quad T:=\frac{2\pi q}{\omega}\,, \label{eq:A}
\end{align}
so that $\|S(t)\|=\|M(t)\|\leq a$ and $S(t)$, $M(t)$ are $T$-periodic.

\begin{assum}
\label{assumption_w}
The probing frequencies satisfy $\omega'_{i}\neq\omega'_{j}$ for all $i\neq j$, and
\begin{align}
\omega'_{i}\neq\omega'_{j}+\omega'_{k}\,, \quad \forall i,j,k\in\{1,\ldots,n\}\,. \label{eq:omega_iNotIn}
\end{align}
\end{assum}

Under Assumption~\ref{assumption_w}, the combinations of frequencies that appear in the demodulated output do not generate DC components that could bias the gradient estimate \cite{GKN:2012}.

The input of the map is $\theta(t)=\hat{\theta}(t)+S(t)$, where $\hat{\theta}(t)\in\mathbb{R}^{n}$ is the output of the integrator, which provides an estimate of $\theta^{\ast}$. Defining the estimation error
\begin{align}
\tilde{\theta}(t)&=\hat{\theta}(t)-\theta^{*}\,,\label{eq:tildeThetai_v1}
\end{align}
the input can be written as
\begin{align}
    \theta(t) = \tilde{\theta}(t) + \theta^{\ast} + S(t)\,. \label{eq:theta_S}
\end{align}
Substituting (\ref{eq:theta_S}) into (\ref{eq:y_v2}), we obtain
\begin{align}
    y(t)&= Q^{\ast}+\frac{1}{2}(\tilde{\theta}(t) + S(t))^{\top}H^{\ast}(\tilde{\theta}(t) + S(t))\,. \label{eq:y_S_v2}
\end{align}
The gradient estimate is obtained by demodulating the measured output with $M(t)$, {\it i.e.},
\begin{align}
\hat{G}(t) = M(t)y(t) \in  \mathbb{R}^{n}\,. \label{eq:ghat}
\end{align}
By substituting (\ref{eq:y_S_v2}) into (\ref{eq:ghat}), it is shown in Appendix~\ref{appendix_ghat} that
\begin{align}
\hat{G}(t)& = \frac{1}{2}M(t)\tilde{\theta}^{\top}(t)H^{\ast}\tilde{\theta}(t) + \frac{1}{2}A^{2}\left(H^{\ast} + \Delta H(t)\right)\tilde{\theta}(t) \nonumber \\
&\quad + \Delta(t)\,, \label{eq:hatG}
\end{align}
where the entries of the matrix $\Delta H(t)\in\mathbb{R}^{n\times n}$ and of the vector $\Delta(t)\in\mathbb{R}^{n}$ are given in (\ref{aeq:DeltaH_ij}) and (\ref{aeq:Delta_i}), respectively. Equivalently, the vector $\Delta(t)$, which does not depend on $\tilde{\theta}(t)$, can be written in the compact form
\begin{align}
\Delta(t)=S(t)\left(Q^{\ast}+\frac{1}{2}S^{\top}(t)H^{\ast}S(t)\right)\,. \label{eq:Delta}
\end{align}
From (\ref{eq:Delta}), since $\|S(t)\|\leq a$ and $|S^{\top}H^{\ast}S|\leq a^{2}h_{M}$,
\begin{align}
\|\Delta(t)\|\leq\bar{d}:=a\left(|Q^{\ast}|+\frac{1}{2}a^{2}h_{M}\right)\,, \quad \forall t\geq 0\,. \label{eq:ell_r}
\end{align}

The following lemma collects the properties of the dither signals that will be used in the analysis.

\begin{lema}\label{lemma:PE}
Let $H(t):=H^{\ast}+\Delta H(t)$. Under Assumption~\ref{assumption_w}, the following properties hold for all $t\geq 0$:
\begin{enumerate}
\item[(i)] (Sign structure) For all $z\in\mathbb{R}^{n}$,
\begin{align}
z^{\top}H^{\ast}A^{2}H(t)z=2\left(M^{\top}(t)H^{\ast}z\right)^{2}\geq 0\,, \label{eq:rank_one}
\end{align}
and $\|A^{2}H(t)\|\leq 2a^{2}h_{M}$.
\item[(ii)] (Persistence of excitation)
\begin{align}
\int_{t}^{t+T}H^{\ast}A^{2}H(\tau)\,d\tau=T\,H^{\ast}A^{2}H^{\ast}\,. \label{eq:PE}
\end{align}
\item[(iii)] (Bounded primitive) The $T$-periodic primitive of $\Delta(t)$ with zero mean, {\it i.e.}, $\Psi_{\Delta}(t)$ with $\dot{\Psi}_{\Delta}=\Delta$ and $\int_{0}^{T}\Psi_{\Delta}(\tau)d\tau=0$, satisfies
\begin{align}
\|\Psi_{\Delta}(t)\|\leq\frac{\kappa_{\Delta}}{\omega}\,, \label{eq:primitives}
\end{align}
where $\kappa_{\Delta}>0$ does not depend on $\omega$.
\end{enumerate}
\end{lema}

\textit{Proof:} (i) From (\ref{eq:y_S_v2}), the term of $y(t)$ that is linear in $\tilde{\theta}$ is $S^{\top}(t)H^{\ast}\tilde{\theta}$. Since $M(t)=S(t)$, the term of $\hat{G}(t)=M(t)y(t)$ that is linear in $\tilde{\theta}$ is $M(t)M^{\top}(t)H^{\ast}\tilde{\theta}$. Comparing with (\ref{eq:hatG}) for all $\tilde{\theta}\in\mathbb{R}^{n}$ yields $\frac{1}{2}A^{2}H(t)=M(t)M^{\top}(t)H^{\ast}$, which implies (\ref{eq:rank_one}) and $\|A^{2}H(t)\|\leq 2\|M(t)\|^{2}h_{M}\leq 2a^{2}h_{M}$. (ii) By Assumption~\ref{assumption_w}, every entry of $\Delta H(t)$ in (\ref{aeq:DeltaH_ij}) is a sum of cosines with frequencies $\omega_{i}\pm\omega_{k}$, $k\neq i$, and $2\omega_{i}$, which are nonzero integer multiples of $2\pi/T$, since $\omega_{i}T=2\pi p_{i}$. Hence, $\int_{t}^{t+T}\Delta H(\tau)d\tau=0$, which yields (\ref{eq:PE}). (iii) By Assumption~\ref{assumption_w}, $\Delta(t)$ in (\ref{aeq:Delta_i}) is a finite sum of sinusoids with nonzero frequencies $\nu\omega$, whose zero-mean primitives have amplitudes divided by $|\nu|\omega$ (see Appendix~\ref{appendix_bounds}). \hfill $\square$

Property (i) states that, although $\frac{1}{2}KA^{2}H(t)$ is not Hurwitz for each $t$, the matrix $H^{\ast}A^{2}H(t)$ is always positive semidefinite, while property (ii) states that its average over one period is the positive definite matrix $H^{\ast}A^{2}H^{\ast}$.

\subsection{Emulation of the Continuous-Time Design}

The feedback gain is chosen as
\begin{align}
K=k\,I_{n}\,, \quad k\in\mathbb{R}\,, \quad \text{sgn}(k)=-\text{sgn}(H^{\ast})\,, \label{eq:K}
\end{align}
{\it i.e.}, $k<0$ for minimization and $k>0$ for maximization. Defining $\bar{k}:=|k|$, one has $kH^{\ast}=-\bar{k}\bar{H}$. The individual adaptation gain of each channel is assigned by the dither amplitudes, since the average gain of the $i$-th channel is $\frac{1}{2}\bar{k}a_{i}^{2}$ (see Remark~\ref{rmk:K}).

The dynamics of the estimation error is governed by the integrator, $\dot{\tilde{\theta}}(t)=\dot{\hat{\theta}}(t)=u(t)$. The continuous-time law $u(t)=K\hat{G}(t)$ is emulated in a sample-and-hold fashion, {\it i.e.}, the control signal is only updated at the time instants $(t_{k})_{k\in\mathbb{N}}$, $t_{0}=0$, generated by an event trigger:
\begin{align}
u(t)=K\hat{G}(t_{k}) \,, \quad \forall t\in[t_{k},t_{k+1}) \,, \quad k\in\mathbb{N}\,. \label{eq:U_event}
\end{align}
The sampling error of the gradient estimate is defined as
\begin{align}
e(t):=\hat{G}(t_{k})-\hat{G}(t) \,, \quad \forall t \in [t_{k}\,, t_{k+1}) \,, \quad k\in \mathbb{N} \,. \label{eq:e_event}
\end{align}
From (\ref{eq:hatG}), (\ref{eq:U_event}) and (\ref{eq:e_event}), the closed-loop dynamics is given by, $\forall t \in [t_{k}\,, t_{k+1})$, $k\in \mathbb{N}$,
\begin{align}
\dot{\tilde{\theta}}(t)& = \frac{1}{2}KA^{2}\left(H^{\ast} +\Delta H(t)\right)\tilde{\theta}(t)+\frac{1}{2}KM(t)\tilde{\theta}^{\top}(t)H^{\ast}\tilde{\theta}(t) \nonumber \\
&\quad +K\Delta(t)+Ke(t)\,. \label{eq:dotTildeTheta_event}
\end{align}

\textit{Closed-loop dynamics in ISS form:} Define the quadratic term and the combined input
\begin{align}
d_{q}(t,\tilde{\theta}):=\frac{1}{2}M(t)\tilde{\theta}^{\top}H^{\ast}\tilde{\theta}\,, \quad \chi(t):=e(t)+d_{q}(t,\tilde{\theta}(t))\,. \label{eq:chi}
\end{align}
Then, without any approximation, the closed-loop system (\ref{eq:dotTildeTheta_event}) can be rewritten as, $\forall t \in [t_{k}\,, t_{k+1})$, $k\in \mathbb{N}$,
\begin{align}
\dot{\tilde{\theta}}(t)&=\frac{1}{2}KA^{2}\left(H^{\ast}+\Delta H(t)\right)\tilde{\theta}(t)+K\Delta(t)+K\chi(t)\,. \label{eq:dotTildeTheta_chi}
\end{align}
System (\ref{eq:dotTildeTheta_chi}) is a linear time-varying system perturbed by the non-vanishing oscillatory term $K\Delta(t)$ and by the input $\chi(t)$, which collects the sampling error $e(t)$, adjusted by the event trigger (see \cite{LJ:2015,LZJ:2020}), and the quadratic term $d_{q}$, which vanishes at $\tilde{\theta}=0$. Notice that the quadratic term affects both the dynamics, through $\chi$, and the measured gradient estimate used by the event trigger. From (\ref{eq:hatG}), Lemma~\ref{lemma:PE}(i) and $\|M(t)\|\leq a$, one has
\begin{align}
\|\hat{G}(t)\|&\leq\ell\|\tilde{\theta}(t)\|+\bar{d}+\frac{1}{2}ah_{M}\|\tilde{\theta}(t)\|^{2}\,, \quad \ell:=a^{2}h_{M}\,, \label{eq:hatG_upper_lin} \\
\|d_{q}(t,\tilde{\theta})\|&\leq\frac{1}{2}ah_{M}\|\tilde{\theta}\|^{2}\,. \label{eq:dq_bound}
\end{align}

\subsection{Event-Triggered Mechanism}

Because $\Delta(t)$ does not vanish at $\tilde{\theta}=0$, the gradient estimate $\hat{G}(t)$ does not vanish either, and it may cross zero. Hence, a purely relative triggering rule could generate arbitrarily small inter-execution times. To overcome this issue, a static event-triggered mechanism with a positive offset is adopted \cite[Section~3.4.1]{LZJ:2020}.

\begin{definition}[Static Event Trigger with Offset] \label{def:staticEventOffset}
Let $\sigma>0$ and $\varepsilon>0$ be design parameters and consider the mapping
\begin{align}
\Xi(\hat{G},e)=\sigma\|\hat{G}\|+\varepsilon-\|e\|\,, \quad \Xi:\mathbb{R}^{n}\times\mathbb{R}^{n}\to\mathbb{R}\,. \label{eq:Xi_event_offset}
\end{align}
The event-triggered controller consists of two components:
\begin{enumerate}
\item an increasing sequence of time instants $I=\{t_{0},t_{1},t_{2},\ldots\}$, with $t_{0}=0$, generated by
\begin{align}
t_{k+1}=\inf\left\{t>t_{k}:\ \Xi(\hat{G}(t),e(t))<0\right\}\,, \label{eq:tk+1_event_offset}
\end{align}
with $t_{k+1}=+\infty$ if the set in (\ref{eq:tk+1_event_offset}) is empty;
\item the control action (\ref{eq:U_event}), updated at the triggering instants.
\end{enumerate}
\end{definition}

Notice that the mechanism (\ref{eq:Xi_event_offset})--(\ref{eq:tk+1_event_offset}) only uses the measured signals $\hat{G}(t)$ and $\hat{G}(t_{k})$, and does not require the knowledge of $\theta^{\ast}$, $Q^{\ast}$ or $H^{\ast}$. By construction,
\begin{align}
\|e(t)\|\leq\sigma\|\hat{G}(t)\|+\varepsilon\,, \quad \forall t\in[t_{k},t_{k+1})\,, \quad k\in\mathbb{N}\,. \label{eq:eUpper_trigger}
\end{align}

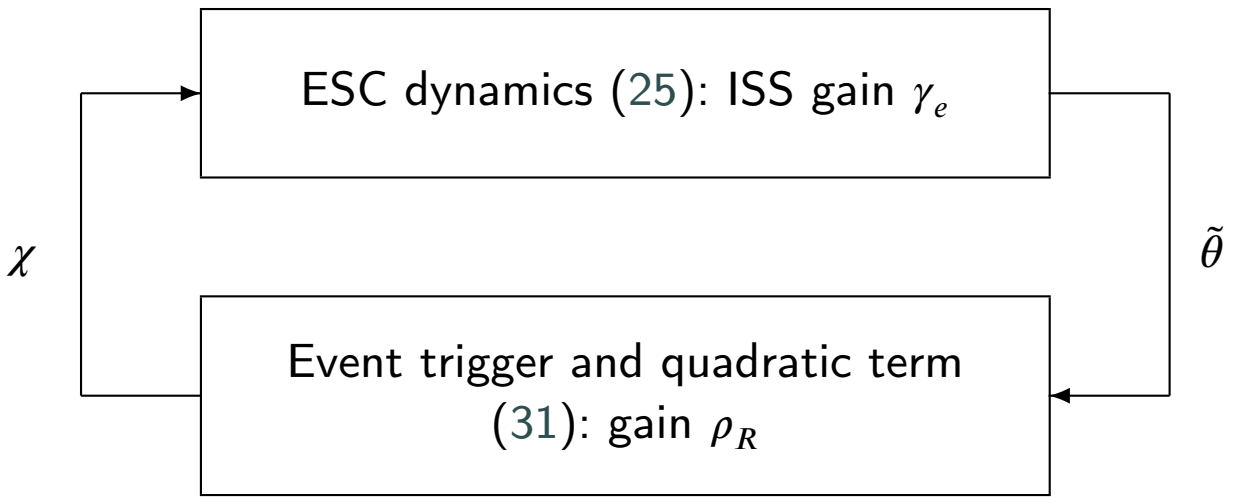
\begin{figure}[pos=!htbp,align=\centering]
\centering
\setlength{\unitlength}{1mm}
\begin{picture}(84,36)
\put(14,23){\framebox(56,11){\small ESC dynamics (\ref{eq:dotTildeTheta_chi}): ISS gain $\gamma_{e}$}}
\put(14,2){\framebox(56,13){\small\shortstack{Event trigger and quadratic term\\(\ref{eq:trigger_gain}): gain $\rho_{R}$}}}
\put(70,28.5){\line(1,0){8}}\put(78,28.5){\line(0,-1){20}}\put(78,8.5){\vector(-1,0){8}}
\put(80,17){\small $\tilde{\theta}$}
\put(14,8.5){\line(-1,0){8}}\put(6,8.5){\line(0,1){20}}\put(6,28.5){\vector(1,0){8}}
\put(1,17){\small $\chi$}
\end{picture}
\caption{Robust event-triggered ESC as an interconnection: small-gain condition $\gamma_{e}\rho_{R}<1$.}
\label{fig:SG}
\end{figure}

\textit{The event trigger as a gain:} Combining (\ref{eq:eUpper_trigger}) with (\ref{eq:hatG_upper_lin}) and (\ref{eq:dq_bound}), the input $\chi$ in (\ref{eq:chi}) satisfies
\begin{align}
\|\chi(t)\|\leq\sigma\ell\|\tilde{\theta}(t)\|+\frac{(1+\sigma)ah_{M}}{2}\|\tilde{\theta}(t)\|^{2}+\delta\,, \nonumber
\end{align}
with $\delta:=\sigma\bar{d}+\varepsilon$, for all $t\in[t_{k},t_{k+1})$, $k\in\mathbb{N}$, where the factor $1+\sigma$ reflects the fact that the quadratic term enters both the dynamics and the triggering rule. Hence, for any $R>0$, while $\|\tilde{\theta}(t)\|\leq R$,
\begin{align}
\|\chi(t)\|\leq\rho_{R}\,\|\tilde{\theta}(t)\|+\delta\,, \quad \rho_{R}:=\sigma\ell+\frac{(1+\sigma)ah_{M}}{2}R\,. \label{eq:trigger_gain}
\end{align}
In the spirit of \cite{LJ:2015,LZJ:2020}, the event trigger, together with the quadratic term, can thus be viewed as a system that maps $\tilde{\theta}$ into $\chi$, with linear gain $\rho_{R}$ and offset $\delta$ on the ball $\|\tilde{\theta}\|\leq R$, as illustrated in Fig.~\ref{fig:SG}. The closed loop is the interconnection of this system with the dynamics (\ref{eq:dotTildeTheta_chi}), which maps $\chi$ into $\tilde{\theta}$. Its stability is analyzed in the next section by means of a small-gain argument.

\section{Main Result}

Define the excitation level and the square root of the condition number of $\bar{H}$,
\begin{align}
\lambda_{\rm PE}:=\lambda_{\min}\left(H^{\ast}A^{2}H^{\ast}\right)>0\,, \quad \varrho:=\sqrt{\frac{h_{M}}{h_{m}}}\,. \label{eq:lambdaPE}
\end{align}

\subsection{ISS of the Extremum Seeking Dynamics}

The following lemma characterizes the robustness of the dynamics (\ref{eq:dotTildeTheta_chi}) with respect to the input $\chi$, regarded as an arbitrary exogenous input, {\it i.e.}, independently of the event trigger and of the quadratic term. It plays the role of the ISS assumption on the controlled system in \cite{LJ:2015,LZJ:2020}. Notice that item (a) is an ISS-Lyapunov inequality for the discrete-time system obtained by sampling $V$ at multiples of the dither period, in the sense of \cite{JW:2002}. Since (\ref{eq:dotTildeTheta_chi}) is a perturbed gradient flow, the result is also related to the small-disturbance ISS property established in \cite{CJS:2024}, here obtained for a time-varying system with a local gain.

\begin{lema}[ISS with respect to $\chi$]\label{lemma:ISS}
Consider system (\ref{eq:dotTildeTheta_chi}), with the gain (\ref{eq:K}), driven by an arbitrary piecewise continuous input $\chi(t)$, and let Assumptions~\ref{assumption1} and \ref{assumption_w} hold. Define
\begin{align}
z(t)&:=\tilde{\theta}(t)-k\Psi_{\Delta}(t)\,, \quad V(t):=z^{\top}(t)\bar{H}z(t)\,, \label{eq:z_V} \\
m_{0}&:=\frac{\bar{k}\lambda_{\rm PE}}{8h_{M}}\,, \quad \gamma_{e}:=c_{\gamma}\frac{\varrho\,h_{M}}{\lambda_{\rm PE}}\,, \label{eq:gamma_e}
\end{align}
where $c_{\gamma}>0$ is a numerical constant ($c_{\gamma}=64$ suffices). There exists $\omega_{0}>0$ such that, for all $\omega>\omega_{0}$ and all $t\geq 0$:
\begin{enumerate}
\item[(a)] (ISS-Lyapunov inequality over one period)
\begin{align}
V(t+T)\leq\left(1-m_{0}T\right)V(t)+T\,\frac{64h_{M}^{2}}{\bar{k}\lambda_{\rm PE}}\,\eta_{t}^{2}\,, \label{eq:ISS_V}
\end{align}
with $\eta_{t}:=\bar{k}\sup_{\tau\in[t,t+T]}\|\chi(\tau)\|+\bar{\nu}$ and $\bar{\nu}:=\bar{k}^{2}a^{2}h_{M}\kappa_{\Delta}/\omega$;
\item[(b)] (ISS gain)
\begin{align}
\|\tilde{\theta}(t)\|&\leq 4\varrho\exp\left(-\frac{m_{0}}{2}t\right)\|\tilde{\theta}(0)\| \nonumber \\
&\quad+\gamma_{e}\sup_{\tau\in[0,t]}\|\chi(\tau)\|+\frac{\gamma_{\omega}}{\omega}\,, \label{eq:ISS_gain}
\end{align}
where $\gamma_{\omega}>0$ does not depend on $\omega$. Moreover, the right-hand side of (\ref{eq:ISS_gain}) depends only on the restriction of $\chi$ to $[0,t]$.
\end{enumerate}
\end{lema}

\textit{Proof:} \textit{Step 1 (Shift of the oscillatory perturbation):} The term $K\Delta(t)$ in (\ref{eq:dotTildeTheta_chi}) does not vanish, but it has zero mean. Since $\dot{\Psi}_{\Delta}=\Delta$ and $K=kI_{n}$, the time-derivative of $z$ in (\ref{eq:z_V}) along (\ref{eq:dotTildeTheta_chi}) is
\begin{align}
\dot{z}(t)&=\frac{k}{2}A^{2}H(t)z(t)+k\chi(t)+\nu(t)\,, \label{eq:dotZ}
\end{align}
where $H(t)=H^{\ast}+\Delta H(t)$ and $\nu(t):=\frac{k^{2}}{2}A^{2}H(t)\Psi_{\Delta}(t)$. From Lemma~\ref{lemma:PE}(i) and (\ref{eq:primitives}),
\begin{align}
\|\nu(t)\|\leq\bar{\nu}\,, \quad \|\tilde{\theta}(t)-z(t)\|\leq\delta_{\omega}:=\frac{\bar{k}\kappa_{\Delta}}{\omega}\,. \label{eq:nu_bound}
\end{align}

\textit{Step 2 (Lyapunov function):} The function $V$ in (\ref{eq:z_V}) satisfies the Rayleigh-Ritz inequality \cite{K:2002}
\begin{align}
h_{m}\|z(t)\|^{2}\leq V(t)\leq h_{M}\|z(t)\|^{2}\,. \label{eq:Rayleigh-Ritz}
\end{align}
Since $k\bar{H}=-\bar{k}H^{\ast}$, the time-derivative of $V$ along (\ref{eq:dotZ}) is
\begin{align}
\frac{dV(\tau)}{d\tau}&=-\bar{k}q(\tau)+2z^{\top}(\tau)\bar{H}\left(k\chi(\tau)+\nu(\tau)\right) \nonumber \\
&\leq-\bar{k}q(\tau)+2h_{M}\eta_{t}\|z(\tau)\|\,, \quad \tau\in[t,t+T]\,, \label{eq:dotV_1}
\end{align}
where $q(\tau):=z^{\top}(\tau)H^{\ast}A^{2}H(\tau)z(\tau)$ satisfies $q(\tau)\geq 0$, from Lemma~\ref{lemma:PE}(i), and the Cauchy-Schwarz inequality \cite{S:2008} was used. The first term in (\ref{eq:dotV_1}) is only negative semidefinite, since, for $n>1$, the rank-one matrix $H^{\ast}A^{2}H(t)$ is singular for each $t$ (for $n=1$, it is a scalar that vanishes whenever $M(t)=0$). Therefore, (\ref{eq:dotV_1}) is integrated over one period $T$ and the persistence of excitation property (\ref{eq:PE}) is used.

\textit{Step 3 (Decrease over one period):} Let $L_{0}:=\bar{k}a^{2}h_{M}$. Since $T=2\pi q/\omega$, there exists $\omega_{0}>0$ such that, for all $\omega>\omega_{0}$,
\begin{align}
L_{0}T\leq\frac{\sqrt{\lambda_{\rm PE}}}{8\,a\,h_{M}}\leq\frac{1}{8}\,, \quad 6h_{M}T\leq\frac{32h_{M}^{2}}{\bar{k}\lambda_{\rm PE}}\,, \quad \bar{k}T\leq\frac{\varrho h_{M}}{\lambda_{\rm PE}}\,, \label{eq:LT}
\end{align}
where $\lambda_{\rm PE}\leq\|H^{\ast}\|^{2}\|A^{2}\|\leq a^{2}h_{M}^{2}$ was used. From Lemma~\ref{lemma:PE}(i) and (\ref{eq:dotZ}), $\|\dot{z}(\tau)\|\leq L_{0}\|z(\tau)\|+\eta_{t}$ for $\tau\in[t,t+T]$, and the Gr\"onwall inequality \cite{K:2002} gives
\begin{align}
\|z(\tau)\|&\leq 2\left(\|z(t)\|+\eta_{t}T\right)\,, \label{eq:z_window} \\
\|z(\tau)-z(t)\|&\leq 2L_{0}T\|z(t)\|+2\eta_{t}T\,. \label{eq:z_variation}
\end{align}
Let $q_{\tau}(x):=x^{\top}H^{\ast}A^{2}H(\tau)x$, so that $q(\tau)=q_{\tau}(z(\tau))$. From Lemma~\ref{lemma:PE}(i), $q_{\tau}$ is a positive semidefinite quadratic form with $q_{\tau}(x)\leq 2a^{2}h_{M}^{2}\|x\|^{2}$, so that $\sqrt{q_{\tau}(\cdot)}$ is a seminorm and, by the triangle inequality and $(x+y)^{2}\geq\frac{1}{2}x^{2}-y^{2}$, $q_{\tau}(z(\tau))\geq\frac{1}{2}q_{\tau}(z(t))-q_{\tau}(z(\tau)-z(t))$. Integrating over $[t,t+T]$, and using (\ref{eq:PE}), (\ref{eq:lambdaPE}), (\ref{eq:LT}) and (\ref{eq:z_variation}),
\begin{align}
\int_{t}^{t+T}q(\tau)d\tau&\geq\frac{T}{2}z^{\top}(t)H^{\ast}A^{2}H^{\ast}z(t) \nonumber \\
&\quad-16a^{2}h_{M}^{2}T^{3}\left(L_{0}^{2}\|z(t)\|^{2}+\eta_{t}^{2}\right) \nonumber \\
&\geq\frac{T\lambda_{\rm PE}}{4}\|z(t)\|^{2}-16a^{2}h_{M}^{2}T^{3}\eta_{t}^{2}\,. \label{eq:PE_integral}
\end{align}
Moreover, from (\ref{eq:z_window}), $\int_{t}^{t+T}\|z\|d\tau\leq 2T(\|z(t)\|+\eta_{t}T)$. Integrating (\ref{eq:dotV_1}) over $[t,t+T]$ and using $16\bar{k}a^{2}h_{M}^{2}T=16h_{M}L_{0}T\leq 2h_{M}$,
\begin{align}
V(t+T)-V(t)&\leq-\frac{T\bar{k}\lambda_{\rm PE}}{4}\|z(t)\|^{2}+4h_{M}\eta_{t}T\|z(t)\| \nonumber \\
&\quad+6h_{M}\eta_{t}^{2}T^{2}\,. \label{eq:deltaV_1}
\end{align}
Using the Peter-Paul inequality \cite{HLP:1952}, $xy\leq\frac{x^{2}}{2\varpi}+\frac{\varpi y^{2}}{2}$ for all $x,y,\varpi>0$, with $x=4h_{M}\eta_{t}$, $y=\|z(t)\|$ and $\varpi=\bar{k}\lambda_{\rm PE}/4$, together with (\ref{eq:Rayleigh-Ritz}) and (\ref{eq:LT}), inequality (\ref{eq:deltaV_1}) leads to (\ref{eq:ISS_V}).

\textit{Step 4 (ISS gain):} Let $\bar{\chi}:=\sup_{\tau\in[0,t]}\|\chi(\tau)\|$, $\bar{\eta}:=\bar{k}\bar{\chi}+\bar{\nu}$ and $\mu_{0}:=64h_{M}^{2}\bar{\eta}^{2}/(\bar{k}\lambda_{\rm PE})$. For every window $[iT,(i+1)T]\subset[0,t]$, one has $\eta_{iT}\leq\bar{\eta}$, so that (\ref{eq:ISS_V}) gives $V((i+1)T)\leq cV(iT)+T\mu_{0}$, with $c:=1-m_{0}T\in(0,1)$. Iterating this inequality, without subtracting the equilibrium value, for all $jT\leq t$, $j\in\mathbb{N}$,
\begin{align}
V(jT)&\leq c^{j}V(0)+T\mu_{0}\sum_{i=0}^{j-1}c^{i}=c^{j}V(0)+\frac{\mu_{0}}{m_{0}}\left(1-c^{j}\right) \nonumber \\
&\leq\exp\left(-m_{0}jT\right)V(0)+\frac{\mu_{0}}{m_{0}}\,, \label{eq:VjT}
\end{align}
since $1-x\leq\exp(-x)$ for all $x\geq 0$. This bound holds for every initial condition. For $\tau\in[jT,\min\{(j+1)T,t\}]$, from (\ref{eq:Rayleigh-Ritz}), (\ref{eq:z_window}) applied on $[jT,\tau]\subset[0,t]$, (\ref{eq:VjT}), $\exp(m_{0}T/2)\leq 2$ and $\sqrt{x+y}\leq\sqrt{x}+\sqrt{y}$ for all $x,y\geq 0$,
\begin{align}
\|z(\tau)\|\leq 4\varrho\exp\left(-\frac{m_{0}}{2}\tau\right)\|z(0)\|+2\sqrt{\frac{\mu_{0}}{m_{0}h_{m}}}+2\bar{\eta}T\,. \label{eq:normZ}
\end{align}
Since $2\sqrt{\mu_{0}/(m_{0}h_{m})}\leq 46\varrho h_{M}\bar{\eta}/(\bar{k}\lambda_{\rm PE})$ and from (\ref{eq:LT}), $2\bar{k}T\leq 2\varrho h_{M}/\lambda_{\rm PE}$, so that $(46+2)\varrho h_{M}/\lambda_{\rm PE}\leq\gamma_{e}$, inequality (\ref{eq:ISS_gain}) follows from (\ref{eq:nu_bound}) and (\ref{eq:normZ}), with $\gamma_{\omega}/\omega$ collecting the terms due to $\bar{\nu}$ and $\delta_{\omega}$, which are of order $1/\omega$. Since only the values of $\chi$ on $[0,t]$ were used, the right-hand side of (\ref{eq:ISS_gain}) depends only on the restriction of $\chi$ to $[0,t]$. \hfill $\square$

\subsection{Small-Gain Condition and Main Theorem}

\begin{theo} \label{thm:RETESC}
Consider the closed-loop system (\ref{eq:dotTildeTheta_event}), with the gain (\ref{eq:K}) and the static event-triggered mechanism with offset given in Definition~\ref{def:staticEventOffset}. Let Assumptions~\ref{assumption1} and \ref{assumption_w} hold, and let $R>0$, $\sigma>0$ and $\varepsilon>0$ be such that the small-gain condition
\begin{align}
\gamma_{e}\,\rho_{R}<1 \label{eq:conditions_thm}
\end{align}
and the offset condition
\begin{align}
\gamma_{e}\,\delta\leq\frac{\left(1-\gamma_{e}\rho_{R}\right)R}{4} \label{eq:offset_cond}
\end{align}
hold, with the ISS gain $\gamma_{e}$ in (\ref{eq:gamma_e}), and the gain $\rho_{R}$ and the offset $\delta=\sigma\bar{d}+\varepsilon$ in (\ref{eq:trigger_gain}). Then, there exists $\omega^{\ast}>0$ such that, for all $\omega>\omega^{\ast}$ and all initial conditions satisfying $\|\theta(0)-\theta^{\ast}\|\leq(1-\gamma_{e}\rho_{R})R/(8\varrho)$, the solutions are defined for all $t\geq 0$, satisfy $\|\tilde{\theta}(t)\|<R$, and there exist constants $M_{\theta}\,,M_{y}\geq 0$ such that
\begin{align}
\|\theta(t)-\theta^{\ast}\|&\leq M_{\theta}\exp\left(-\frac{m}{2}t\right) \nonumber \\
&\quad+\mathcal{O}\left(a+\frac{\gamma_{e}\delta}{1-\gamma_{e}\rho_{R}}+\frac{1}{\omega}\right)\,, \label{eq:normTheta_thm} \\
|y(t)-Q^{\ast}|&\leq M_{y}\exp\left(-mt\right) \nonumber \\
&\quad+\mathcal{O}\left(a^{2}+\frac{\gamma_{e}^{2}\delta^{2}}{\left(1-\gamma_{e}\rho_{R}\right)^{2}}+\frac{1}{\omega^{2}}\right)\,, \label{eq:normY_thm}
\end{align}
with the constants $M_{\theta}$ and $M_{y}$ depending on the initial condition $\theta(0)$, and with the convergence rate
\begin{align}
m:=\left[1-\left(\gamma_{e}\rho_{R}\right)^{2}\right]m_{0}=\left[1-\left(\gamma_{e}\rho_{R}\right)^{2}\right]\frac{\bar{k}\lambda_{\rm PE}}{8h_{M}}\,, \label{eq:m_rate}
\end{align}
which is explicitly degraded by the loop gain $\gamma_{e}\rho_{R}$ of the event-triggered interconnection. In addition, there exists a lower bound $\tau^{\ast}>0$ for the inter-execution interval $t_{k+1}-t_{k}$, for all $k\in\mathbb{N}$, precluding the Zeno behavior.
\end{theo}

\textit{Proof:} The proof of the theorem is divided into two parts: stability analysis and avoidance of Zeno behavior. Let $t_{\infty}:=\lim_{k\to\infty}t_{k}\leq+\infty$. Since the control signal (\ref{eq:U_event}) is constant between two consecutive events, $\dot{\tilde{\theta}}(t)=K\hat{G}(t_{k})$ is constant on each $[t_{k},t_{k+1})$, so that $\tilde{\theta}(t)$ is continuous, piecewise affine and defined on $[0,t_{\infty})$, without finite escape time. Step~1 of Part A shows that $\|\tilde{\theta}(t)\|<R$ on $[0,t_{\infty})$. Part B uses only this fact to show that $t_{\infty}=+\infty$, so that Steps~2--5 of Part A hold for all $t\geq 0$.

\begin{flushleft}
\underline{\it A. Stability Analysis}
\end{flushleft}

\textit{Step 1 (Invariance of the ball $\|\tilde{\theta}\|<R$):} Let $\varsigma:=1-\gamma_{e}\rho_{R}\in(0,1]$ and let $\omega^{\ast}\geq\omega_{0}$ be such that $\gamma_{\omega}/\omega<\varsigma R/4$ for all $\omega>\omega^{\ast}$. Since $S(0)=0$, one has $\tilde{\theta}(0)=\theta(0)-\theta^{\ast}$ and, hence, $4\varrho\|\tilde{\theta}(0)\|\leq\varsigma R/2$. Suppose, by contradiction, that there exists $t_{e}\in(0,t_{\infty})$ such that $\|\tilde{\theta}(t_{e})\|=R$ and $\|\tilde{\theta}(t)\|<R$ for all $t\in[0,t_{e})$. Then, from (\ref{eq:trigger_gain}), $\|\chi(t)\|\leq\rho_{R}R+\delta$ for all $t\in[0,t_{e}]$. Since $\chi(t)$ is piecewise continuous and the right-hand side of (\ref{eq:ISS_gain}) depends only on the restriction of $\chi$ to $[0,t_{e}]$, Lemma~\ref{lemma:ISS}(b) can be applied on $[0,t_{e}]$, with $\chi$ regarded as an exogenous input (extended, for instance, by zero after $t_{e}$). From (\ref{eq:conditions_thm}) and (\ref{eq:offset_cond}), this yields
\begin{align}
\|\tilde{\theta}(t_{e})\|&\leq 4\varrho\|\tilde{\theta}(0)\|+\gamma_{e}\rho_{R}R+\gamma_{e}\delta+\frac{\gamma_{\omega}}{\omega} \nonumber \\
&<\frac{\varsigma R}{2}+\left(1-\varsigma\right)R+\frac{\varsigma R}{4}+\frac{\varsigma R}{4}=R\,, \label{eq:first_exit}
\end{align}
which is a contradiction. Therefore, $\|\tilde{\theta}(t)\|<R$ for all $t\in[0,t_{\infty})$, so that (\ref{eq:trigger_gain}) holds along the solutions. Moreover, on this ball, the vector field between events is uniformly bounded, since $\|\dot{\tilde{\theta}}(t)\|=\bar{k}\|\hat{G}(t_{k})\|\leq\bar{k}a\bar{y}$, with $\bar{y}$ defined in Part B, which does not depend on $k$. As shown in Part B, these facts imply $t_{\infty}=+\infty$.

\textit{Step 2 (Closing the loop):} From (\ref{eq:trigger_gain}) and (\ref{eq:nu_bound}), $\|\chi(\tau)\|\leq\rho_{R}\|z(\tau)\|+\rho_{R}\delta_{\omega}+\delta$. Then, from (\ref{eq:dotZ}), for $\tau\in[t,t+T]$, $\|\dot{z}(\tau)\|\leq L\|z(\tau)\|+\hat{\eta}$, with $L:=\bar{k}(a^{2}h_{M}+\rho_{R})$ and $\hat{\eta}:=\bar{k}(\delta+\rho_{R}\delta_{\omega})+\bar{\nu}$. Let $\omega^{\ast}$ be also such that $LT\leq 1/8$ for all $\omega>\omega^{\ast}$. By the Gr\"onwall inequality \cite{K:2002}, $\|z(\tau)\|\leq 2(\|z(t)\|+\hat{\eta}T)$ and, therefore, the input of the ISS-Lyapunov inequality (\ref{eq:ISS_V}) satisfies
\begin{align}
\eta_{t}\leq 2\bar{k}\rho_{R}\|z(t)\|+\eta'\,, \quad \eta':=\bar{k}\delta+\bar{k}\rho_{R}\left(2\hat{\eta}T+\delta_{\omega}\right)+\bar{\nu}\,. \label{eq:eta_closed}
\end{align}

\textit{Step 3 (Small-gain condition):} Substituting (\ref{eq:eta_closed}) into (\ref{eq:ISS_V}), using $(x+y)^{2}\leq 2x^{2}+2y^{2}$ and (\ref{eq:Rayleigh-Ritz}),
\begin{align}
V(t+T)&\leq\left(1-m_{0}T+T\frac{512h_{M}^{2}\bar{k}\rho_{R}^{2}}{\lambda_{\rm PE}h_{m}}\right)V(t) \nonumber \\
&\quad+T\frac{128h_{M}^{2}\eta'^{2}}{\bar{k}\lambda_{\rm PE}}\,. \label{eq:SG_V}
\end{align}
From (\ref{eq:gamma_e}), with $c_{\gamma}=64$ and $\varrho^{2}=h_{M}/h_{m}$, one has $512h_{M}^{2}\bar{k}\rho_{R}^{2}/(\lambda_{\rm PE}h_{m})=(\gamma_{e}\rho_{R})^{2}m_{0}$, {\it i.e.}, the coefficient of $V(t)$ in (\ref{eq:SG_V}) is $1-mT$, with $m$ given in (\ref{eq:m_rate}). The small-gain condition (\ref{eq:conditions_thm}) guarantees $m>0$, so that the loop gain $\gamma_{e}\rho_{R}$ of the interconnection in Fig.~\ref{fig:SG} only reduces the convergence rate, without destroying the contraction. Hence, defining
\begin{align}
\mu:=\frac{128h_{M}^{2}\eta'^{2}}{\bar{k}\lambda_{\rm PE}}\,, \label{eq:m_mu}
\end{align}
one has
\begin{align}
V(t+T)\leq\left(1-mT\right)V(t)+T\mu\,. \label{eq:deltaV_2}
\end{align}

\textit{Step 4 (Convergence):} Proceeding as in Step~4 of the proof of Lemma~\ref{lemma:ISS}, with $m$ and $\mu$ in place of $m_{0}$ and $\mu_{0}$, one gets
\begin{align}
\|\tilde{\theta}(t)\|&\leq 4\varrho\exp\left(-\frac{m}{2}t\right)\|\tilde{\theta}(0)\|+\bar{r}\,, \quad \forall t\geq 0\,, \label{eq:normTildeTheta}
\end{align}
with
\begin{align}
\bar{r}:=\frac{\gamma_{e}\eta'}{\bar{k}\left(1-\gamma_{e}\rho_{R}\right)}+2\hat{\eta}T+(4\varrho+1)\delta_{\omega}\,, \nonumber
\end{align}
where $2\sqrt{\mu/(m_{0}h_{m})}=\gamma_{e}\eta'/\bar{k}$ (with $c_{\gamma}=64$) and\linebreak $1/\sqrt{1-(\gamma_{e}\rho_{R})^{2}}\leq 1/(1-\gamma_{e}\rho_{R})$ were used. Since $\eta'=\bar{k}\delta+\mathcal{O}(1/\omega)$, $\hat{\eta}T=\mathcal{O}(1/\omega)$ and $\delta_{\omega}=\mathcal{O}(1/\omega)$, one has
\begin{align}
\bar{r}\leq\frac{\gamma_{e}\delta}{1-\gamma_{e}\rho_{R}}+\mathcal{O}\left(\frac{1}{\omega}\right)\,. \label{eq:rBar}
\end{align}
Therefore, $\tilde{\theta}(t)$ converges exponentially to a ball whose radius is the classical small-gain estimate: the ISS gain $\gamma_{e}$ times the offset $\delta=\sigma\bar{d}+\varepsilon$ of the event trigger, amplified by $1/(1-\gamma_{e}\rho_{R})$, up to terms of order $1/\omega$.

\textit{Step 5 (Bounds on $\theta$ and $y$):} From (\ref{eq:theta_S}), $\theta(t)-\theta^{\ast}=\tilde{\theta}(t)+S(t)$ and, since $S(0)=0$ and $\|S(t)\|\leq a$,
\begin{align}
\|\theta(t)-\theta^{\ast}\|&\leq\|\tilde{\theta}(t)\|+\|S(t)\| \nonumber \\
&\leq 4\varrho\exp\left(-\frac{m}{2}t\right)\|\theta(0)-\theta^{\ast}\|+\bar{r}+a\,. \label{eq:theta_4}
\end{align}
Defining the error variable $\tilde{y}(t):=y(t)-Q^{\ast}$, using (\ref{eq:y_v2}) and the Cauchy-Schwarz inequality \cite{S:2008}, we get $|\tilde{y}(t)|\leq\frac{1}{2}h_{M}\|\theta(t)-\theta^{\ast}\|^{2}$ and, substituting (\ref{eq:theta_4}), with $M_{\theta}:=4\varrho\|\theta(0)-\theta^{\ast}\|$,
\begin{align}
|\tilde{y}(t)|&\leq\frac{h_{M}}{2}\left[M_{\theta}\exp\left(-\frac{m}{2}t\right)+\bar{r}+a\right]^{2}\,. \label{eq:tildeY_2}
\end{align}
By using the Young inequality \cite{K:2002}, $(x+y)^{2}\leq 2x^{2}+2y^{2}$, first with $x=M_{\theta}\exp(-\frac{m}{2}t)$ and $y=\bar{r}+a$, and then with $x=\bar{r}$ and $y=a$, inequality (\ref{eq:tildeY_2}) is upper bounded by
\begin{align}
|y(t)-Q^{\ast}|&\leq h_{M}M_{\theta}^{2}\exp\left(-mt\right)+2h_{M}\left(\bar{r}^{2}+a^{2}\right)\,. \label{eq:tildeY_3}
\end{align}
Therefore, by defining the nonnegative constants
\begin{align}
M_{\theta}&=4\varrho\|\theta(0)-\theta^{\ast}\|\,, \label{eq:M_theta} \\
M_{y}&=h_{M}M_{\theta}^{2}\,, \label{eq:M_y}
\end{align}
and recalling (\ref{eq:rBar}) and (\ref{eq:m_rate}), inequalities (\ref{eq:theta_4}) and (\ref{eq:tildeY_3}) satisfy (\ref{eq:normTheta_thm}) and (\ref{eq:normY_thm}), respectively.

\begin{flushleft}
\underline{\it B. Avoidance of Zeno Behavior}
\end{flushleft}

From Step~1 of Part A, $\|\tilde{\theta}(t)\|<R$ for all $t\in[0,t_{\infty})$. Let $\bar{\omega}':=\max_{i}\omega_{i}'$ and $\bar{y}:=|Q^{\ast}|+\frac{1}{2}h_{M}(R+a)^{2}$, so that $|y(t)|\leq\bar{y}$ and $\|\hat{G}(t)\|=\|S(t)\||y(t)|\leq a\bar{y}$. Defining $\phi(t):=\tilde{\theta}(t)+S(t)$, so that $y=Q^{\ast}+\frac{1}{2}\phi^{\top}H^{\ast}\phi$, and using the subscript $k$ for the values at $t=t_{k}$, the sampling error (\ref{eq:e_event}) can be written as
\begin{align}
e(t)&=\left(S_{k}-S(t)\right)y_{k}+S(t)\left(y_{k}-y(t)\right)\,, \label{eq:e_split}
\end{align}
for all $t\in[t_{k},t_{k+1})$.
Since $|a_{i}\sin(\omega_{i}t_{k})-a_{i}\sin(\omega_{i}t)|\leq a_{i}\omega\bar{\omega}'(t-t_{k})$, one has $\|S_{k}-S(t)\|\leq a\omega\bar{\omega}'(t-t_{k})$. Moreover, using the identity $\phi_{k}^{\top}H^{\ast}\phi_{k}-\phi^{\top}H^{\ast}\phi=(\phi_{k}-\phi)^{\top}H^{\ast}(\phi_{k}+\phi)$ and the Cauchy-Schwarz inequality \cite{S:2008},
\begin{align}
|y_{k}-y(t)|\leq h_{M}(R+a)\|\phi_{k}-\phi(t)\|\,. \label{eq:y_variation}
\end{align}
Since the control signal is held constant between two consecutive events, $\dot{\tilde{\theta}}(t)=k\hat{G}(t_{k})$, $\forall t\in[t_{k},t_{k+1})$, and, therefore,
\begin{align}
\|\phi_{k}-\phi(t)\|\leq\left(\bar{k}a\bar{y}+a\omega\bar{\omega}'\right)(t-t_{k})\,. \label{eq:phi_variation}
\end{align}
Now, plugging (\ref{eq:y_variation}) and (\ref{eq:phi_variation}) into (\ref{eq:e_split}) and using the Triangle inequality \cite{A:1957}, one arrives at
\begin{align}
\|e(t)\|\leq L_{e}(t-t_{k})\,, \quad \forall t\in[t_{k},t_{k+1})\,, \label{eq:eLinear}
\end{align}
with
\begin{align}
L_{e}:=a\omega\bar{\omega}'\bar{y}+a\,h_{M}(R+a)\left(\bar{k}a\bar{y}+a\omega\bar{\omega}'\right)\,. \label{eq:Le}
\end{align}
According to (\ref{eq:Xi_event_offset}) and (\ref{eq:tk+1_event_offset}), and since $e(t)$ is continuous on $[t_{k},t_{k+1})$, at the next event one has $\|e(t_{k+1}^{-})\|\geq\sigma\|\hat{G}(t_{k+1})\|+\varepsilon\geq\varepsilon$. Since $e(t_{k})=0$, from (\ref{eq:eLinear}), a lower bound for the inter-execution time is found as
\begin{align}
t_{k+1}-t_{k}\geq\tau^{\ast}:=\frac{\varepsilon}{L_{e}}>0\,, \quad \forall k\in\mathbb{N}\,. \label{eq:tauAst}
\end{align}
Since $\tau^{\ast}$ does not depend on $k$, $t_{\infty}=+\infty$ (or $t_{k+1}=+\infty$ for some $k$), so that the Zeno behavior is avoided and, since $\|\tilde{\theta}(t)\|<R$, the solutions are defined for all $t\geq 0$. \hfill $\square$

\begin{rmk}[Small-gain interpretation]
The small-gain condition (\ref{eq:conditions_thm}) involves the product of the ISS gain $\gamma_{e}$ of the extremum seeking dynamics from $\chi$ to $\tilde{\theta}$ (Lemma~\ref{lemma:ISS}) and the gain $\rho_{R}$ from $\tilde{\theta}$ to $\chi$ in (\ref{eq:trigger_gain}), and it is the counterpart of the condition $\underline{\alpha}^{-1}\circ\gamma\circ\rho<\text{Id}$ in \cite{LJ:2015,LZJ:2020}. The gain $\rho_{R}=\sigma\ell+\frac{1}{2}(1+\sigma)ah_{M}R$ has two contributions: the relative threshold $\sigma$ of the event trigger and the radius $R$ of the region of operation, through the quadratic term of the map, which affects both the dynamics and the measured gradient used by the event trigger. Notice that $\gamma_{e}$ does not depend on $\bar{k}$ and is inversely proportional to the excitation level $\lambda_{\rm PE}$. Moreover, the radius in (\ref{eq:rBar}) is the classical estimate $\gamma_{e}\delta/(1-\gamma_{e}\rho_{R})$ of the ultimate bound of a small-gain interconnection with offset $\delta$, and the convergence rate (\ref{eq:m_rate}) makes explicit the price paid for the event-triggered implementation: the nominal rate $m_{0}$ of the continuously updated loop is multiplied by $1-(\gamma_{e}\rho_{R})^{2}$, which decreases as the relative threshold $\sigma$ (through $\rho_{R}$) increases, and recovers $m_{0}$ as $\gamma_{e}\rho_{R}\to 0$.
\end{rmk}

\begin{rmk}[Feasibility and region of attraction]\label{rmk:feasibility}
From (\ref{eq:gamma_e}) and (\ref{eq:trigger_gain}), the small-gain condition (\ref{eq:conditions_thm}) reads
\begin{align}
\sigma a^{2}h_{M}+\frac{1+\sigma}{2}ah_{M}R<\frac{\lambda_{\rm PE}}{64\varrho h_{M}}\,. \nonumber
\end{align}
The design parameters can thus be chosen in the following order:
\begin{enumerate}
\item the gain $k$ in (\ref{eq:K}) and the dither amplitudes $a_{i}$, which determine $\lambda_{\rm PE}$, $\varrho$, $\ell$, $\bar{d}$ and $\gamma_{e}$;
\item a preliminary relative threshold $\sigma_{0}$ such that $\sigma_{0}a^{2}h_{M}<\lambda_{\rm PE}/(64\varrho h_{M})$;
\item a radius $R$ satisfying
\begin{align}
0<R<\frac{2}{(1+\sigma_{0})ah_{M}}\left(\frac{\lambda_{\rm PE}}{64\varrho h_{M}}-\sigma_{0}a^{2}h_{M}\right)\,, \label{eq:R_choice}
\end{align}
which reserves an explicit part of the small-gain margin for the quadratic term;
\item the relative threshold $\sigma\leq\min\{\sigma_{0},\varsigma R/(8\gamma_{e}\bar{d})\}$ and the offset $\varepsilon\leq\varsigma R/(8\gamma_{e})$, with $\varsigma=1-\gamma_{e}\rho_{R}$ evaluated at $\sigma_{0}$, so that (\ref{eq:offset_cond}) holds;
\item the frequency $\omega>\omega^{\ast}$.
\end{enumerate}
Since $\rho_{R}$ in (\ref{eq:trigger_gain}) is increasing in $\sigma$, (\ref{eq:R_choice}) and $\sigma\leq\sigma_{0}$ guarantee the small-gain condition (\ref{eq:conditions_thm}), so that reducing $\sigma$ in step 4) does not affect the choice of $R$. Moreover, since $\lambda_{\rm PE}\leq\|H^{\ast}\|^{2}\|A^{2}\|\leq a^{2}h_{M}^{2}$, (\ref{eq:R_choice}) implies $R<a/(32\varrho)$, {\it i.e.}, the admissible region of operation is at most of the order of the dither amplitude, which is the price paid for a local result on the original nonlinear closed loop.
\end{rmk}

\begin{rmk}[Choice of a scalar gain]\label{rmk:K}
Consider a general gain $K$ and a quadratic Lyapunov function $V=\tilde{\theta}^{\top}P\tilde{\theta}$. The linear term of (\ref{eq:dotTildeTheta_event}), which, from the proof of Lemma~\ref{lemma:PE}(i), is given by
\begin{align}
\frac{1}{2}KA^{2}H(t)\tilde{\theta}=KM(t)M^{\top}(t)H^{\ast}\tilde{\theta}\,, \nonumber
\end{align}
contributes $\tilde{\theta}^{\top}(uv^{\top}+vu^{\top})\tilde{\theta}$ to $\dot{V}$, with $u=PKM(t)$ and $v=H^{\ast}M(t)$. Since the eigenvalues of $uv^{\top}+vu^{\top}$ are $\|u\|\|v\|(\cos\varphi\pm 1)$, where $\varphi$ is the angle between $u$ and $v$, this contribution is nonpositive for all $M(t)$ if and only if $PK=-\lambda H^{\ast}$ for some $\lambda>0$, {\it i.e.}, $P=-\lambda H^{\ast}K^{-1}$. For an unknown $H^{\ast}$, $P$ is symmetric only if $K$ commutes with $H^{\ast}$, which motivates the choice $K=kI_{n}$ in (\ref{eq:K}). This choice does not reduce the design freedom of the average adaptation gains, which are $\frac{1}{2}\bar{k}a_{i}^{2}$ and can be assigned individually through the dither amplitudes.
\end{rmk}

\begin{rmk}[Design trade-offs]
The residual set in (\ref{eq:normTheta_thm}) is composed of the dither amplitude $a$, the term $\mathcal{O}(1/\omega)$ due to the oscillatory perturbation $\Delta(t)$, and the term $\gamma_{e}\delta/(1-\gamma_{e}\rho_{R})$ introduced by the event trigger. The offset $\varepsilon>0$ is essential to obtain the uniform lower bound (\ref{eq:tauAst}), since $\Delta(t)$ does not vanish at $\tilde{\theta}=0$; the resulting practical stability with respect to a non-vanishing matched perturbation is in the spirit of \cite{KK:2024}. Since $\tau^{\ast}=\mathcal{O}(\varepsilon/\omega)$, increasing $\omega$ reduces the residual set but requires faster sampling, which is consistent with the fact that the control signal must be updated faster than the dither oscillations. Moreover, the high-frequency oscillations due to $S(t)$ and $M(t)$, which serve as excitation probing for the adaptive algorithm, are still present in $\theta(t)$ and $y(t)$.
\end{rmk}

\section{Simulation Results}

Consider the multivariable static map (\ref{eq:y_v1})--(\ref{eq:y_v3}) with input $\theta(t)\in\mathbb{R}^{2}$ and unknown parameters
\begin{align}
H^{\ast}=\begin{bmatrix} 10 & 3 \\ 3 & 4\end{bmatrix}>0\,, \quad Q^{\ast}=100\,, \quad \theta^{\ast}=\begin{bmatrix} 2 \\ 4\end{bmatrix}\,. \label{eq:sim_map}
\end{align}
The dither signals (\ref{eq:S_v1})--(\ref{eq:M_v1}) have amplitudes $a_{1}=a_{2}=0.1$ and frequencies $\omega_{1}=3$~rad/s and $\omega_{2}=1$~rad/s, which satisfy Assumption~\ref{assumption_w}. Since $H^{\ast}>0$, the gain (\ref{eq:K}) is chosen as $K=-0.2I_{2}$. The initial estimate is $\hat{\theta}(0)=[2.5\,,\ 5]^{\top}$, and the event-triggered mechanism of Definition~\ref{def:staticEventOffset} uses $\sigma=0.5$ and $\varepsilon=0.01$. The closed-loop system was simulated over $800$~s with a fixed integration step of $10^{-3}$~s.

\begin{figure}[pos=!htbp,align=\centering]
\centering
\includegraphics[width=0.9\columnwidth]{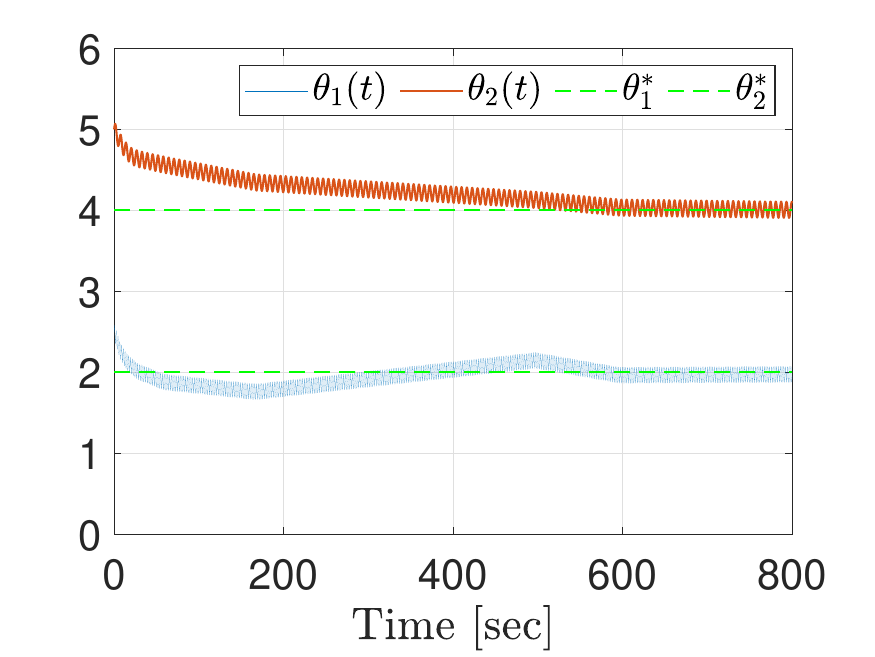}
\caption{Input $\theta(t)$ of the static map and optimizer $\theta^{\ast}$.}
\label{fig:sim_theta}
\end{figure}

\begin{figure}[pos=!htbp,align=\centering]
\centering
\includegraphics[width=0.9\columnwidth]{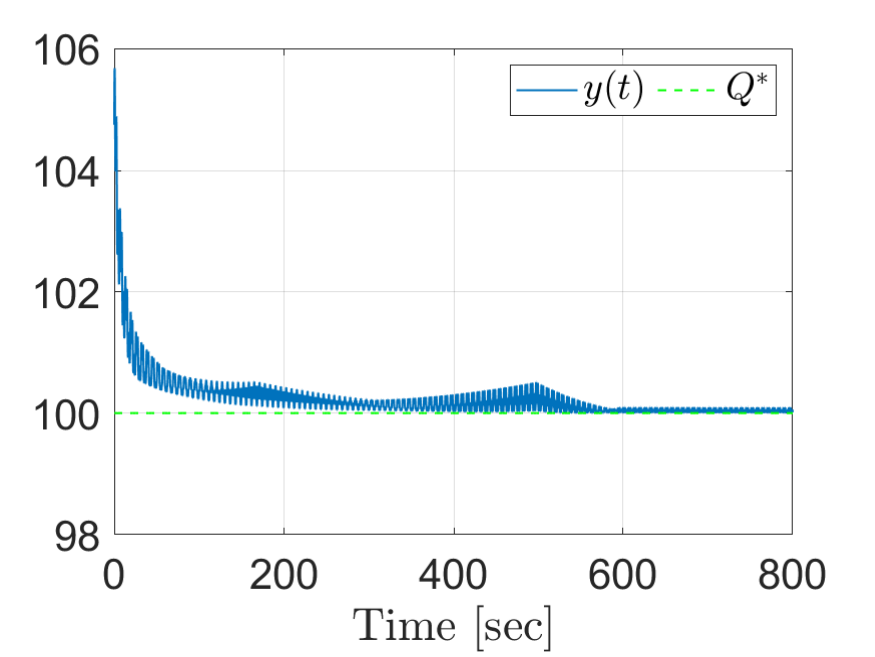}
\caption{Output $y(t)$ of the static map and extremum value $Q^{\ast}$.}
\label{fig:sim_y}
\end{figure}

Fig.~\ref{fig:sim_theta} shows that both components of $\theta(t)$ converge to a neighborhood of the optimizer $\theta^{\ast}$. The component $\theta_{2}(t)$ oscillates, due to the dither, around a trend that decreases from $5$ to $4$, while $\theta_{1}(t)$ reaches the vicinity of $\theta_{1}^{\ast}=2$ in about $30$~s, presents a slow excursion around $\theta_{1}^{\ast}$, and settles after approximately $600$~s. The remaining small oscillations are due to the dither signal $S(t)$, whose amplitude $a_{i}=0.1$ defines the residual set $\mathcal{O}(a)$ in (\ref{eq:normTheta_thm}). Accordingly, Fig.~\ref{fig:sim_y} shows that the output $y(t)$ decreases from $y(0)=104.75$ (with an early peak of approximately $105.7$ due to the dither) to a small neighborhood of the minimum value $Q^{\ast}=100$, in agreement with (\ref{eq:normY_thm}).

\begin{figure}[pos=!htbp,align=\centering]
\centering
\includegraphics[width=0.9\columnwidth]{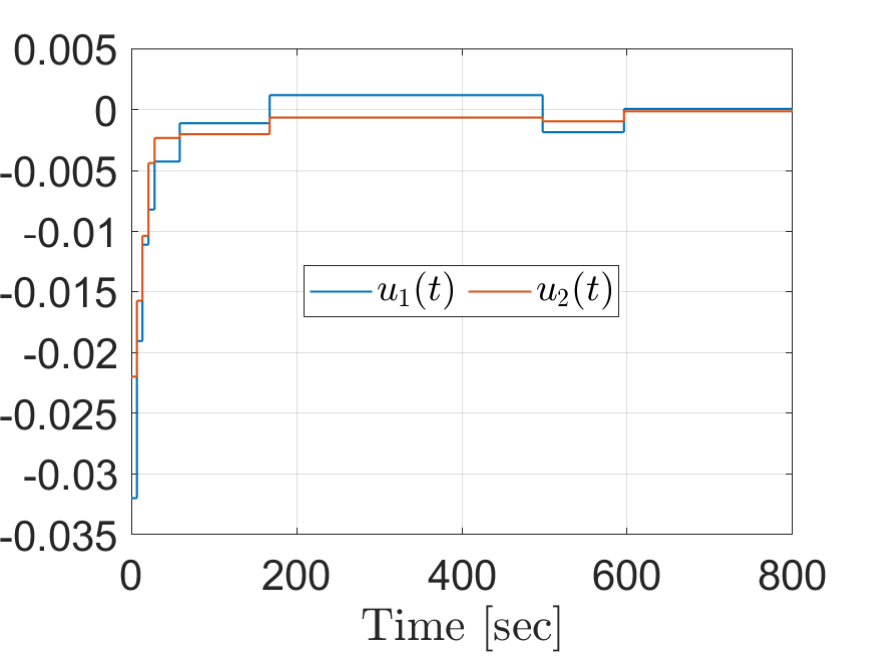}
\caption{Piecewise-constant control signal $u(t)=K\hat{G}(t_{k})$.}
\label{fig:sim_u}
\end{figure}

The control signal $u(t)=K\hat{G}(t_{k})$ is depicted in Fig.~\ref{fig:sim_u}. It is piecewise constant and is only updated at the triggering instants generated by (\ref{eq:Xi_event_offset})--(\ref{eq:tk+1_event_offset}). Most of the updates occur during the initial transient, when the gradient estimate changes more significantly, whereas the control signal remains constant for long time intervals as $\theta(t)$ approaches $\theta^{\ast}$, and $u(t)$ becomes approximately zero after $600$~s.

\begin{figure}[pos=!htbp,align=\centering]
\centering
\includegraphics[width=0.9\columnwidth]{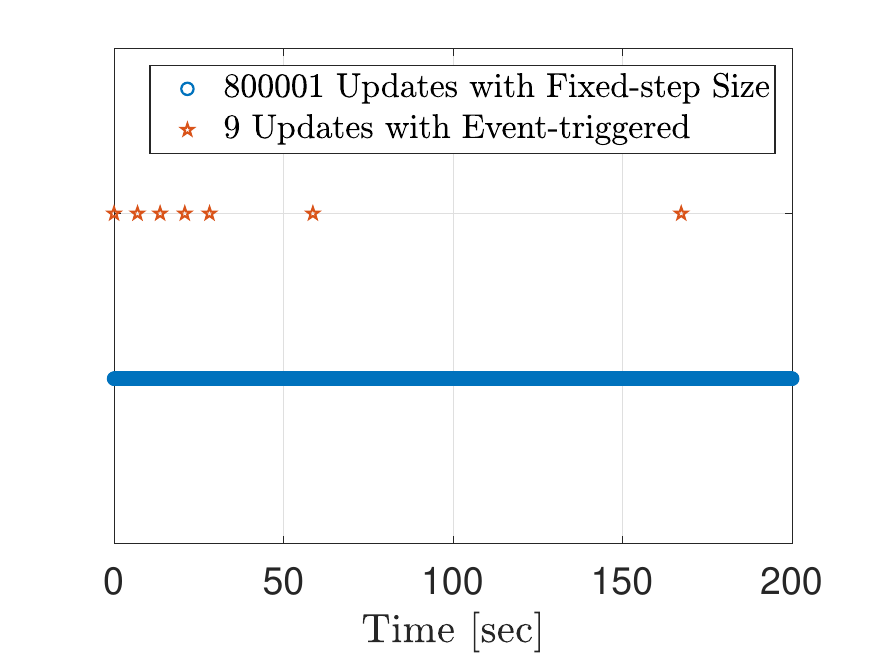}
\caption{Control updates: fixed-step implementation and proposed event-triggered implementation (zoom over the first $200$~s; the totals in the legend refer to the whole $800$~s run).}
\label{fig:sim_updates}
\end{figure}

Finally, Fig.~\ref{fig:sim_updates} compares the number of control updates of the proposed scheme with that of a fixed-step implementation; the plot is a zoom over the first $200$~s, whereas the totals in the legend refer to the whole $800$~s run. While the fixed-step implementation requires $800\,001$ updates, the event-triggered implementation requires only $9$ updates over the whole simulation, {\it i.e.}, a reduction of more than $99.99\%$. The shortest inter-execution intervals, of about $7$~s, occur during the initial transient, and no accumulation of events is observed, which is in accordance with the lower bound (\ref{eq:tauAst}) that precludes the Zeno behavior.

\section{Conclusions}

A robust event-triggered gradient-based extremum seeking scheme was proposed for multivariable quadratic static maps. The triggering rule is implemented directly on the measured gradient estimate and includes a positive offset, which makes it robust with respect to the non-vanishing oscillatory perturbations generated by the dither signals. The closed loop was analyzed as the interconnection of the extremum seeking dynamics and the event trigger: the ISS gain of the former was obtained directly on the exact estimation error dynamics, without averaging theorems, by means of a persistence of excitation argument, and stability follows from a small-gain condition with the gain of the event trigger, in which the quadratic term of the map is treated, together with the sampling error, as an input. Local exponential practical stability of the original nonlinear closed loop was guaranteed for sufficiently large dither frequencies, while an explicit uniform lower bound for the inter-execution times precludes the Zeno behavior. A numerical example illustrated the convergence of the proposed scheme and the significant reduction in the number of control updates with respect to a fixed-step implementation. Future work includes dynamic triggering mechanisms and the extension to Newton-based schemes and to maps with actuation dynamics.

\appendix

\section*{Appendix}

\section{Gradient Estimate} \label{appendix_ghat}

From (\ref{eq:S_v1}) and (\ref{eq:theta_S}), the $i$-th component of the input vector is
\begin{align}
\theta_{i}(t)&=\tilde{\theta}_{i}(t)+a_{i}\sin\left(\omega_i t\right)+\theta_{i}^{*}\,.\label{eq:thetai_v1}
\end{align}
Substituting (\ref{eq:thetai_v1}) into (\ref{eq:y_v3}) gives
\begin{align}
y(t) ={}& Q^{\ast} + \frac{1}{2}\sum_{j=1}^{n}\sum_{k=1}^{n}H_{jk}^{\ast}
\big(\tilde{\theta}_{j}(t)+a_{j}\sin(\omega_j t)\big) \nonumber \\
&\times\big(\tilde{\theta}_{k}(t)+a_{k}\sin(\omega_k t)\big)\,. \label{aeq:y_i}
\end{align}
Then, the $i$-th component of the gradient estimate (\ref{eq:ghat}) is
\begin{align}
\hat{G}_{i}(t) ={}& a_{i}\sin(\omega_{i}t)y(t) \nonumber \\
={}& a_{i}\sin(\omega_{i}t)Q^{\ast}
+\frac{a_{i}}{2}\sin(\omega_{i}t)\sum_{j=1}^{n}\sum_{k=1}^{n}H_{jk}^{\ast} \nonumber \\
&\times\big(\tilde{\theta}_{j}(t)+a_{j}\sin(\omega_j t)\big)
\big(\tilde{\theta}_{k}(t)+a_{k}\sin(\omega_k t)\big)\,.
\end{align}
By carrying out the product in the summation, one has
\begin{align}
\hat{G}_{i}(t) =& \frac{a_{i}}{2}\sin(\omega_{i}t)\,\tilde{\theta}^{\top}(t)H^{\ast}\tilde{\theta}(t)
+ a_{i}\sin(\omega_{i}t)\,Q^{\ast} \nonumber \\
&+ \sum_{j=1}^{n}\sum_{k=1}^{n} H_{jk}^{\ast} \Bigg(
\frac{a_{i}a_{j}}{2}\tilde{\theta}_{k}(t) \sin(\omega_i t)\sin(\omega_{j}t) \nonumber \\
&+ \frac{a_{i}a_{k}}{2}\tilde{\theta}_{j}(t) \sin(\omega_i t)\sin(\omega_{k}t) \nonumber \\
&+ \frac{a_{i}a_{j}a_{k}}{2} \sin(\omega_i t)\sin(\omega_j t)\sin(\omega_{k}t)
\Bigg).
\end{align}
Expanding the products of sine terms by means of trigonometric identities, one gets
\begin{align}
&\!\!\!\hat{G}_{i}(t) {=} \frac{a_{i}}{2}\sin(\omega_{i}t)\,\tilde{\theta}^{\top}(t)H^{\ast}\tilde{\theta}(t)
{+} a_{i}\sin(\omega_{i}t)\,Q^{\ast} \nonumber \\
&\!\!\!{+} \sum_{j=1}^{n}\sum_{k=1}^{n} H_{jk}^{\ast} \Bigg(\!\! \frac{a_{i}a_{j}}{4} \Big(\!\!\cos((\omega_i {-} \omega_j) t) {-} \cos((\omega_{i} {+} \omega_{j})t)\Big)\tilde{\theta}_{k}(t) \nonumber \\
&\!\!\!{+} \frac{a_{i}a_{k}}{4} \Big(\cos((\omega_i - \omega_k) t) - \cos((\omega_i + \omega_{k})t)\Big)\tilde{\theta}_{j}(t) \nonumber \\
&\!\!\!{+} \frac{a_{i}a_{j}a_{k}}{8} \Big(\sin((\omega_i - \omega_j {+} \omega_k) t)+ \sin((\omega_i + \omega_j - \omega_k)t) \nonumber \\
&\!\!\! {-} \sin((\omega_i - \omega_j - \omega_k)t)- \sin((\omega_i + \omega_j + \omega_k)t)\Big)
\Bigg).
\end{align}
Since $H^{\ast}$ is symmetric, {\it i.e.}, $H_{jk}^{\ast}=H_{kj}^{\ast}$, interchanging the indices $j$ and $k$ shows that the two cosine terms in the summation are identical. Moreover, for $k = i$, $\cos((\omega_i - \omega_k)t) = 1$ and $\cos((\omega_i + \omega_k)t) = \cos(2\omega_it)$. Hence, separating the terms with $k = i$ from those with $k \neq i$, the $i$-th component of the gradient estimate can be expressed as
\begin{align}
\hat{G}_{i}(t) {=}& \frac{a_{i}}{2}\sin(\omega_{i}t)\tilde{\theta}^{\top}(t)H^{\ast}\tilde{\theta}(t) \nonumber \\
&{+}\frac{a_{i}^{2}}{2}\sum_{j=1}^{n}\left(H_{ij}^{\ast}+\Delta H_{ij}(t)\right)\tilde{\theta}_{j}(t){+}\Delta_{i}(t)\,, \label{eq:hatG_i}
\end{align}
with
\begin{align}
\Delta H_{ij}(t) :={}& -H_{ij}^{\ast}\cos(2\omega_{i}t) +\sum_{\substack{k=1 \\ k\neq i}}^{n}H_{kj}^{\ast}\frac{a_{k}}{a_{i}}\cos((\omega_{i}-\omega_{k})t) \nonumber \\
&-\sum_{\substack{k=1 \\ k\neq i}}^{n}H_{kj}^{\ast}\frac{a_{k}}{a_{i}}\cos((\omega_{i}+\omega_{k})t)\,,\label{aeq:DeltaH_ij}
\end{align}
and
\begin{align}
\Delta_{i}(t) :={}& a_{i}Q^{\ast}\sin(\omega_{i}t) \nonumber \\
&+ \frac{a_{i}}{8}\sum_{j=1}^{n}\sum_{k=1}^{n}H_{jk}^{\ast}a_{j}a_{k}\sin((\omega_{i}+\omega_{j}-\omega_{k})t) \nonumber \\
&+\frac{a_{i}}{8}\sum_{j=1}^{n}\sum_{k=1}^{n}H_{jk}^{\ast}a_{j}a_{k}\sin((\omega_{i}-\omega_{j}+\omega_{k})t) \nonumber \\
&-\frac{a_{i}}{8}\sum_{j=1}^{n}\sum_{k=1}^{n}H_{jk}^{\ast}a_{j}a_{k}\sin((\omega_{i}+\omega_{j}+\omega_{k})t) \nonumber \\
&-\frac{a_{i}}{8}\sum_{j=1}^{n}\sum_{k=1}^{n}H_{jk}^{\ast}a_{j}a_{k}\sin((\omega_{i}-\omega_{j}-\omega_{k})t)\,. \label{aeq:Delta_i}
\end{align}
Writing (\ref{eq:hatG_i}) in vector form, with $\Delta H(t)=[\Delta H_{ij}(t)]$ and $\Delta(t)=[\Delta_{1}(t),\ldots,\Delta_{n}(t)]^{\top}$, leads to (\ref{eq:hatG}). Under Assumption~\ref{assumption_w}, every frequency appearing in (\ref{aeq:DeltaH_ij}) and (\ref{aeq:Delta_i}) is nonzero, so that $\Delta H(t)$ and $\Delta(t)$ have zero mean.

\section{Primitive of the Oscillatory Perturbation} \label{appendix_bounds}

By Assumption~\ref{assumption_w}, all the frequencies $\omega_{i}$ and $\omega_{i}\pm\omega_{j}\pm\omega_{k}$ in (\ref{aeq:Delta_i}) are nonzero integer multiples of $2\pi/T$, so that $\Delta(t)$ is $T$-periodic with zero mean. Integrating each sinusoid and choosing the integration constants so that $\Psi_{\Delta}$ has zero mean, {\it i.e.}, replacing each $\sin(\nu\omega t)$ by $-\cos(\nu\omega t)/(\nu\omega)$, (\ref{eq:primitives}) holds with $\kappa_{\Delta}:=\|[\kappa_{\Delta,i}]\|$, where
\begin{align}
\kappa_{\Delta,i}&:=\frac{a_{i}|Q^{\ast}|}{\omega_{i}'}+\frac{a_{i}}{8}\sum_{j=1}^{n}\sum_{k=1}^{n}|H_{jk}^{\ast}|a_{j}a_{k}\,\Bigg(\frac{1}{|\omega_{i}'+\omega_{j}'-\omega_{k}'|} \nonumber \\
&\quad+\frac{1}{|\omega_{i}'-\omega_{j}'+\omega_{k}'|}+\frac{1}{\omega_{i}'+\omega_{j}'+\omega_{k}'} \nonumber \\
&\quad+\frac{1}{|\omega_{i}'-\omega_{j}'-\omega_{k}'|}\Bigg)\,. \nonumber
\end{align}

\section*{Acknowledgments}

The authors wish to express their deep appreciation to Professor Eduardo D. Sontag, whose seminal contributions to input-to-state stability theory have profoundly influenced the field of nonlinear control and served as a continuous source of inspiration for their research.

\bibliographystyle{cas-model2-names}

\bibliography{cas-refs}

\bio{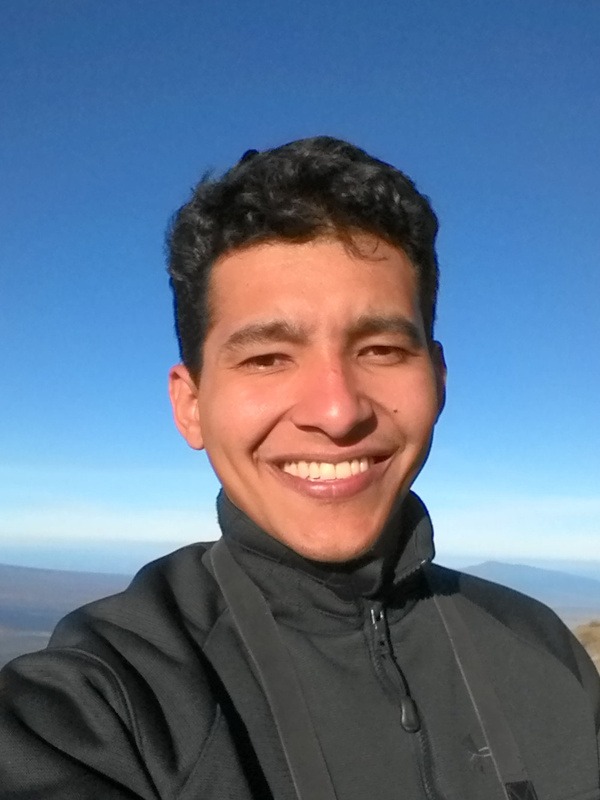}
\textbf{Victor Hugo Pereira Rodrigues} received the B.Sc. and M.Sc. degrees in Electronics Engineering from the State University of Rio de Janeiro (UERJ) in 2016 and 2018, respectively. In 2022, he obtained the D.Sc. degree in Electrical Engineering from the Federal University of Rio de Janeiro. In 2020, he was awarded the Bolsa Nota 10 (Highest Rank Scholarship Prize), sponsored by the Brazilian agency FAPERJ. In 2024, he joined UERJ as an Associate Professor. 
His research interests include nonlinear control theory, adaptive and learning systems, hybrid systems, extremum seeking, and game theory.
\endbio

\bio{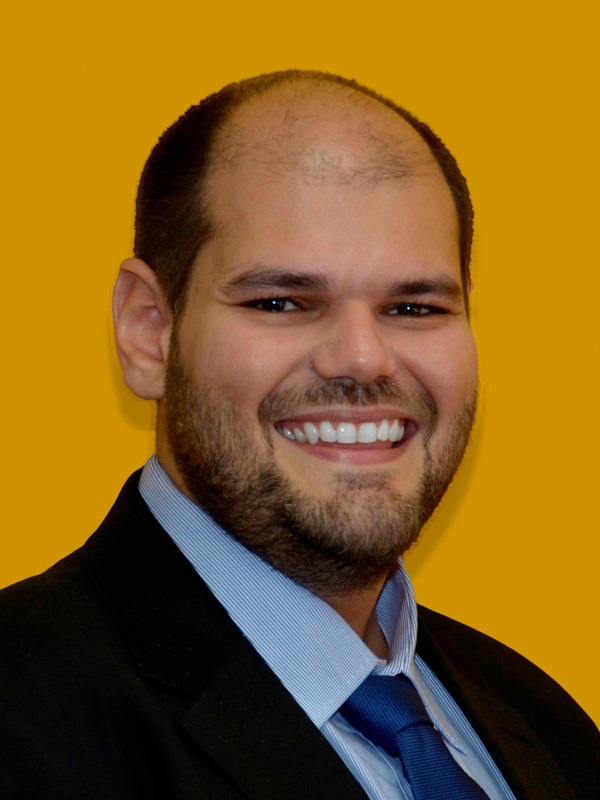}
\textbf{Tiago Roux Oliveira} (Senior Member, IEEE) is currently Professor at State University of Rio de Janeiro and author of over 300 publications and the SIAM book Extremum Seeking through Delays and PDEs (2022). He serves as Associate Editor for several control journals (including IEEE Transactions on Automatic Control), chaired the IFAC TC on Adaptive and Learning Systems (2020--2026), and was elected President of the Brazilian Society of Automatics (2023--2025). His awards include the 2021 IEEE TCST Outstanding Paper Award.
\endbio

\bio{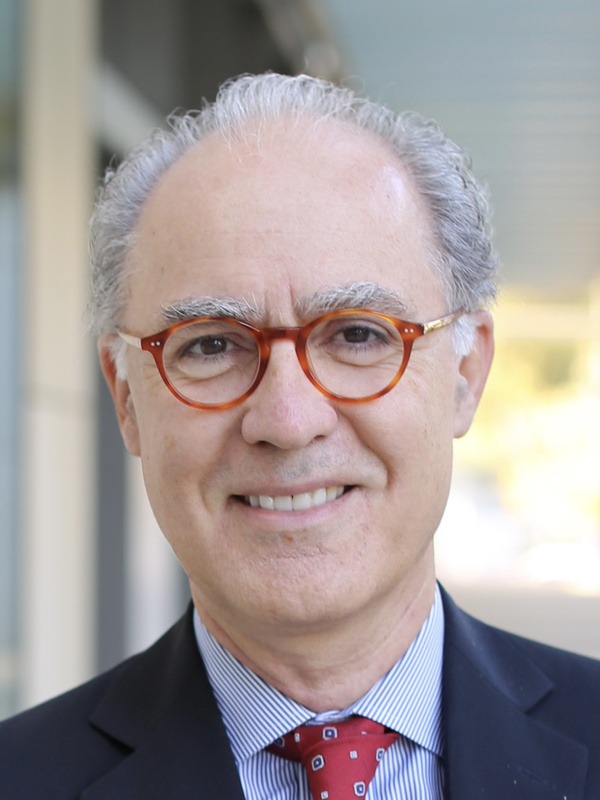}
\textbf{Miroslav Krsti{\'c}} is Fellow of SIAM, IEEE, IFAC, ASME, AAAS, IET, AIAA (AF), and Serbian Academy of Sciences and Arts. His awards include the SIAM Reid Prize, Bellman, Oldenburger, Ragazzini, Chestnut, Paynter, Nyquist Lecture, Bode Lecture, IFAC Nonlinear Control, IFAC Ruth Curtain DPS, IFAC Adaptive and Learning Systems, Axelby, and Schuck ('96 and '19). He has held chief or senior editorial positions for IEEE Transactions on Automatic Control, Systems \& Control Letters, and Automatica. Professor Krstic has co-authored 19 books on adaptive, nonlinear, and stochastic control, extremum seeking, control of PDE systems including turbulent flows, and control of delay systems.
\endbio

\bio{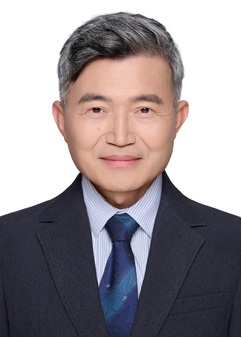}
\textbf{Zhong-Ping Jiang} received the M.Sc. degree in statistics from the University of Paris XI, France, in 1989, and the Ph.D. degree in automatic control and mathematics from ParisTech-Mines, France, in 1993. He is currently an Institute Professor in the Department of Electrical and Computer Engineering at the NYU Tandon School of Engineering. His research interests include stability theory, robust, adaptive, and distributed nonlinear control, robust adaptive dynamic programming, reinforcement learning, and their applications to information, mechanical, transportation, and biological systems. Prof. Jiang currently serves on the Board of Governors of the IEEE Intelligent Transportation Systems Society and leads its Distinguished Lecturer Program. He has served as Deputy Editor-in-Chief, Senior Editor, and Associate Editor for numerous journals. He is a Clarivate Analytics Highly Cited Researcher and is recognized among Stanford University's Top 2\% of the world's most highly cited scientists. In 2022, Prof. Jiang received the Excellence in Research Award from the NYU Tandon School of Engineering. He is a Foreign Member of the Academia Europaea (Academy of Europe) and the European Academy of Sciences and Arts, and a Fellow of IEEE, IFAC, CAA, AAIA, and AAAS.
\endbio

\end{document}